\documentclass[11pt,a4paper]{amsart}
\usepackage[T1]{fontenc}
\usepackage{lmodern}
\usepackage{amsmath,amssymb,amsthm}
\usepackage[a4paper,textwidth=150mm,textheight=234mm,centering]{geometry}
\usepackage{microtype}
\usepackage{xcolor}
\definecolor{linkink}{RGB}{23,76,89}
\usepackage[colorlinks=true,linkcolor=linkink,citecolor=linkink,urlcolor=linkink]{hyperref}
\hypersetup{pdftitle={The Relative James Constant and Its Duality Equality},
	pdfsubject={Geometry of real and complex normed spaces},
	pdfkeywords={James constant, duality, uniform non-squareness, normed spaces}}

\newtheorem{theorem}{Theorem}[section]
\newtheorem{lemma}[theorem]{Lemma}
\newtheorem{proposition}[theorem]{Proposition}
\newtheorem{corollary}[theorem]{Corollary}
\theoremstyle{definition}
\newtheorem{definition}[theorem]{Definition}
\newtheorem{example}[theorem]{Example}
\numberwithin{equation}{section}
\newtheorem{remark}[theorem]{Remark}
\newcommand{\norm}[1]{\lVert #1\rVert}
\newcommand{\Jr}{J_{\mathrm r}}
\newcommand{\Sr}{S_{\mathrm r}}
\newcommand{\CNJ}{C_{\mathrm{NJ}}}
\newcommand{\Real}{\operatorname{Re}}
\newcommand{\R}{\mathbb{R}}
\newcommand{\doi}[1]{\href{https://doi.org/#1}{\nolinkurl{#1}}}
\newcommand{\qpair}[2]{Q_X(#1,#2)}
\allowdisplaybreaks[1]
\author[Junxiang Qi, Qi Liu ]
{Junxiang Qi$^{1}$, 
	Qi Liu$^{1,*}$ }

\makeatletter
\let\originalsetauthors\@setauthors
\def\@setauthors{%
	\originalsetauthors
	\begingroup
	\centering\normalfont\small
	$^{1}$School of Mathematics and Statistics,
	Anqing Normal University,\\
	Anqing 246133, P. R. China\par
	\endgroup
}
\makeatother

\thanks{$^{*}$Corresponding author.}

\thanks{E-mail addresses:
	\texttt{y25060009@stu.aqnu.edu.cn} (J. Qi);
	\texttt{liuq325@mail2.sysu.edu.cn} (Q. Liu).}

\begin{document}
	\title{A New Self-Dual Geometric Constant of James Type}

	\begin{abstract}
		Inspired by the classical James constant, we introduce
		a new geometric constant $\Jr(X)$, called the relative
		James constant, which retains the minimum structure
		of the classical James constant.
		We exhibit a normed plane for which $\Jr(X)>J(X)$,
		showing that the two constants are genuinely distinct.
		Furthermore, we resolve an open problem posed by Alonso
		and Mart\'in (arXiv:2604.02918) concerning the duality
		of the Dunkl--Williams constant.
		These results suggest that exact duality invariance
		is not restricted to geometric constants of a particular
		algebraic form, but is closely related to the underlying
		normalization structure.
	\end{abstract}
	\maketitle
	
	\section{Introduction}
	
	The norms of the sum and difference of two vectors play a central role
	in the geometry of normed spaces. By the Jordan--von Neumann theorem,
	the parallelogram identity characterizes inner product norms
	\cite{jordan}. Clarkson's von Neumann--Jordan constant measures the
	departure from this identity \cite{clarkson}. For a nonzero normed
	space $X$, let $S_X=\{x\in X:\norm{x}=1\}$ and set
	\begin{align}
		\CNJ(X)
		&=\sup_{(x,y)\ne(0,0)}
		\frac{\norm{x+y}^{2}+\norm{x-y}^{2}}
		{2\bigl(\norm{x}^{2}+\norm{y}^{2}\bigr)},
		\label{eq:cnj}\\
		J(X)
		&=\sup_{u,v\in S_X}\min\{\norm{u+v},\norm{u-v}\}.
		\label{eq:j}
	\end{align}
	The James constant $J(X)$ measures how close the sum and difference
	of a pair of unit vectors can simultaneously come to norm $2$.
	The condition $J(X)<2$ is equivalent to uniform non-squareness,
	which James showed implies reflexivity for Banach spaces \cite{james}.
	Gao and Lau also used an upper bound on $J(X)$ to establish uniform
	normal structure \cite{gaolau}.
	
	The von Neumann--Jordan constant is self-dual. Indeed, on
	$X\oplus_2 X$, the operator
	\[
	H(x,y)=\frac{1}{\sqrt{2}}(x+y,x-y)
	\]
	satisfies $\norm{H}^{2}=\CNJ(X)$. Under the canonical identification
	of $(X\oplus_2 X)^*$ with $X^*\oplus_2 X^*$, the adjoint $H^*$
	has the same sum--difference form. Hence $\norm{H^*}^{2}=\CNJ(X^*)$,
	and the equality of the norms of $H$ and $H^*$ gives
	$\CNJ(X)=\CNJ(X^*)$.
	
	The classical James constant can change under duality. In response
	to a question of Gao and Lau \cite[Question~7.3]{gaolau},
	Kato, Maligranda and Takahashi \cite{kato} proved that
	\[
	2J(X)-2\leq J(X^*)\leq 1+\frac{J(X)}{2}
	\]
	for real Banach spaces of dimension at least two. These inequalities
	show that uniform non-squareness is preserved under duality.
	The same authors gave a normed plane with $J(X)\ne J(X^*)$.
	Exact equality does hold for certain classes of normed planes.
	Saito, Sato and Tanaka \cite{saito2015} proved it for symmetric
	absolute norms, and Komuro, Saito and Tanaka \cite{komuro2018}
	extended it to $\pi/2$-rotation invariant norms.
	
	These results motivate a James-type constant that retains the minimum
	in \eqref{eq:j}, characterizes uniform non-squareness, and is self-dual
	for arbitrary normed spaces. To this end, we allow the two input vectors
	to have different lengths and normalize each of the two output norms
	by the length of its corresponding input vector. Varying the ratio of
	the input lengths allows the two quotients to be balanced. This balance
	is the key step in proving self-duality of the resulting relative James
	constant.
	
	The Dunkl--Williams constant provides another instance in which
	normalization raises a duality question. In their recent work, Alonso and Mart\'in
	\cite{alonso-martin} carried out delicate computations
	of the Dunkl--Williams constant for several nontrivial
	normed planes, providing valuable insights into its
	geometric behavior. They also noted that the equality
	$DW(X)=DW(X^*)$ remained open for general normed spaces. We prove this equality by a separate
	argument and establish comparisons between the Dunkl--Williams
	constant and the relative James constant.
	
	The preceding discussion leads naturally to the following
	question.
	
	\medskip
	\noindent
	\textbf{Question.}
	\textit{Is it possible to construct a James-type geometric
		constant that retains the minimum structure of the classical
		James constant, characterizes uniform non-squareness, and
		has exactly the same value on every normed space and its dual?}
	\medskip
	
	More specifically, can a suitable relative normalization
	of the sum and difference of two vectors restore the
	duality symmetry without abandoning the minimum operation?
	
	In the present paper, we give an affirmative answer to
	these questions by introducing the relative James constant.
	The essential idea is to relax the equal-length restriction
	and compare each of the two output norms with its
	corresponding input norm.

	Several generalizations of the James constant retain the minimum of
	two norms. Dhompongsa, Kaewkhao and Tasena
	\cite{dhompongsa-james} introduced the three-vector family
	\[
	J(a,X)=\sup\left\{\min\{\norm{x+y},\norm{x-z}\}:
	x,y,z\in B_X,\ \norm{y-z}\leq a\norm{x}\right\},
	\qquad a\geq 0,
	\]
	where $B_X$ is the closed unit ball. For real Banach spaces of dimension
	at least two, $J(0,X)=J(X)$. Jiao and Guo \cite{jiao-guo} used this
	family to estimate the weakly convergent sequence coefficient and
	derive sufficient conditions for normal structure.
	
	Liu, Sarfraz and Li \cite{liu-sarfraz-li} introduced the
	weighted family
	\[
	J_\lambda(X)=\sup_{u,v\in S_X}
	\min\{\norm{\lambda u+(1-\lambda)v},
	\norm{\lambda u-(1-\lambda)v}\},
	\qquad 0<\lambda<1.
	\]
	Here $2J_{1/2}(X)=J(X)$. Sain, Ghosh and Paul \cite{sain}
	related attainment of the corresponding local constant to isosceles
	orthogonality. Another approach, studied by Fu et al.\ \cite{fu}
	and included in the skew family of Rao et al.\ \cite{rao}, takes
	the minimum of $\norm{u+\tau v}$ and $\norm{\tau u-v}$ for a fixed
	parameter $\tau>0$.
	
	For nonzero $x,y$, set $u=x/\norm{x}$, $v=y/\norm{y}$ and
	$\lambda=\norm{x}/(\norm{x}+\norm{y})$. In our relative construction,
	the same two weighted norms as in $J_\lambda(X)$ give the quotients
	\[
	\frac{\norm{\lambda u+(1-\lambda)v}}{\lambda}
	\quad\text{and}\quad
	\frac{\norm{\lambda u-(1-\lambda)v}}{1-\lambda}.
	\]
	We take their minimum and optimize over both the weight $\lambda$
	and the unit directions $u,v$.

	Parameterized James-type constants already use weighted sum and difference
	expressions. For example, the minimum case of the skew family studied by
	Fu et al.\ \cite{fu} and Rao et al.\ \cite{rao} uses
	$\min\{\norm{u+\tau v},\norm{\tau u-v}\}$ for a fixed parameter $\tau$ and
	unit vectors $u,v$. Here the two weights are reciprocal and the parameter
	is optimized together with the directions. Equivalently, each output
	length is compared with the length of its corresponding input.
	
	\begin{definition}\label{def:relative}
		For $x,y\in X\setminus\{0\}$, define
		\begin{equation}\label{eq:q}
			\qpair{x}{y}=\min\left\{
			\frac{\norm{x+y}}{\norm{x}},\frac{\norm{x-y}}{\norm{y}}\right\}.
		\end{equation}
		The \emph{relative James constant} of $X$ is
		\begin{equation}\label{eq:jr}
			\Jr(X)=\sup_{x,y\in X\setminus\{0\}}\qpair{x}{y}.
		\end{equation}
	\end{definition}
	
	Putting $x=\norm{x}u$ and $y=\norm{y}v$ gives the equivalent formula
	\begin{equation}\label{eq:radial}
		\Jr(X)=\sup_{u,v\in S_X,\ t>0}
		\min\{\norm{u+tv},\norm{t^{-1}u-v}\}.
	\end{equation}
	The slice $t=1$ is $J(X)$. Freeing the ratio $t=\norm{y}/\norm{x}$ lets
	the two quotients be made equal for any two fixed unit directions. This
	balance converts the weighted pairing of the two outputs into a common
	lower bound. The underlying algebra is the symmetry of the sum--difference
	map $(x,y)\mapsto(x+y,x-y)$ in the pairing with $X^*\times X^*$. The
	choice of weight makes that symmetry effective for the minimum in
	\eqref{eq:q}.
	
	\begin{remark}
		The letter $Q$ refers to the quotient structure, while the
		subscript $r$ in $\Jr(X)$ stands for ``relative'', emphasizing
		that each output norm is normalized by the norm of its
		corresponding input vector. In particular, when $\norm{x}=\norm{y}$,
		the relative quotient reduces to the classical James expression
		for the corresponding unit vectors.
	\end{remark}
	\section{The duality equality}
	
	Throughout, $X^*$ denotes the space of continuous linear functionals over
	the scalar field of $X$. In the complex case we use real parts of functional
	evaluations. For real scalars, $\Real$ acts as the identity.
	
	\begin{theorem}\label{thm:dual}
		For every nonzero real or complex normed space $X$,
		\begin{equation}\label{eq:dual}
			\Jr(X)=\Jr(X^*).
		\end{equation}
	\end{theorem}

	The essential reason for the self-duality of $\Jr(X)$
	lies in the combination of relative normalization and
	the symmetry of the sum--difference map under dual pairing.
	Unlike the classical James constant $J(X)$, which is
	restricted to pairs of unit vectors and fails to be
	self-dual in general, the relative James constant allows
	the two input vectors to have different lengths.
	This additional freedom makes it possible to balance
	the two relative quotients, thereby converting the
	minimum structure into a common bound that can be
	transferred between $X$ and $X^*$.
	Thus, exact self-duality is achieved not by abandoning
	the minimum operation, but by modifying the underlying
	normalization structure.

	\begin{lemma}\label{lem:balance}
		Let $u,v\in S_X$. There is a unique $t_0>0$ for which
		\begin{equation}\label{eq:balanced}
			A(t_0)=B(t_0)=m,\qquad
			A(t)=\norm{u+tv},\quad B(t)=\norm{t^{-1}u-v}.
		\end{equation}
		This $t_0$ lies in $[\sqrt{2}-1,\sqrt{2}+1]$, and $m\ge1$. Moreover,
		\begin{equation}\label{eq:radial-optimum}
			\max_{t>0}\min\{A(t),B(t)\}=m
			=\min_{t>0}\max\{A(t),B(t)\}.
		\end{equation}
	\end{lemma}
	
	\begin{proof}
		The functions $A$ and $B$ are continuous on $(0,\infty)$. As $t\downarrow0$,
		$A(t)\to1$ and $B(t)\to\infty$. As $t\to\infty$, $A(t)\to\infty$ and
		$B(t)\to1$. Thus a crossing exists. The triangle and reverse triangle
		inequalities give $1/t_0-1\le B(t_0)=A(t_0)\le1+t_0$ and
		$t_0-1\le A(t_0)=B(t_0)\le1+1/t_0$. Solving the two scalar inequalities
		gives the asserted interval.
		
		Since $2u$ and $2t v$ are respectively the sum and the difference of
		$u+tv$ and $u-tv$, for every $t>0$ we have
		\begin{equation}\label{eq:triangle-recover}
			2\max\{1,t\}\le A(t)+tB(t).
		\end{equation}
		At a crossing this yields $m\ge 2\max\{1,t_0\}/(1+t_0)\ge1$.
		If $m=1$, then $t_0=1$.
		
		For $0<t<t_0$, convexity of $t\mapsto A(t)$ on $[0,\infty)$ and $A(0)=1$
		give $A(t)\le 1+(t/t_0)(m-1)\le m$. Set $b(r)=\norm{ru-v}$ for $r\ge0$.
		Since $b(0)=1$ and $b(1/t_0)=m$, convexity at $1/t_0$ between $0$ and $1/t$
		gives $B(t)=b(1/t)\ge 1+(t_0/t)(m-1)\ge m$.
		For $t>t_0$, applying the same convexity inequalities to $A$ and $b$ yields
		$A(t)\ge 1+(t/t_0)(m-1)\ge m$ and
		$B(t)\le 1+(t_0/t)(m-1)\le m$. This proves \eqref{eq:radial-optimum}.
		When $m>1$, the comparisons with $m$ are strict away from $t_0$. When $m=1$,
		any additional crossing would have value $1$ by these comparisons and
		would have to occur at $t=1$ by \eqref{eq:triangle-recover}. This proves
		uniqueness.
	\end{proof}
	
	\newpage
	\enlargethispage{2\baselineskip}
	\begin{proof}[Proof of Theorem~\ref{thm:dual}]
		Fix $x,y\in X\setminus\{0\}$ and set $k=\qpair{x}{y}$. By Hahn--Banach,
		choose $f,g\in S_{X^*}$ such that $f(x+y)=\norm{x+y}$ and
		$g(x-y)=\norm{x-y}$. If an output vanishes, any unit functional serves
		for that output. Apply Lemma~\ref{lem:balance} in $X^*$ to $f,g$ and choose
		$s>0$ so that the two quotients for $(f,sg)$ equal $M$. Then
		\begin{equation}\label{eq:dual-balance}
			\norm{f+sg}=M,\qquad \norm{f-sg}=sM,\qquad M\le\Jr(X^*).
		\end{equation}
		By the definition of $k$ and the identity for the paired sums,
		\begin{align*}
			k\bigl(\norm{x}+s\norm{y}\bigr)
			&\le \norm{x+y}+s\norm{x-y}\\
			&=\Real\bigl[(f+sg)(x)+(f-sg)(y)\bigr]\\
			&\le M\bigl(\norm{x}+s\norm{y}\bigr).
		\end{align*}
		Division and the supremum over $x,y$ give $\Jr(X)\le\Jr(X^*)$.
		
		For the reverse inequality, let $\varphi,\psi\in X^*\setminus\{0\}$ and put
		$k^*=Q_{X^*}(\varphi,\psi)$. For each $\varepsilon>0$, the definition of
		the dual norm provides $u,v\in S_X$ with
		\begin{align*}
			\Real\bigl[(\varphi+\psi)(u)\bigr]&\ge\norm{\varphi+\psi}-\varepsilon\norm{\varphi},\\
			\Real\bigl[(\varphi-\psi)(v)\bigr]&\ge\norm{\varphi-\psi}-\varepsilon\norm{\psi}.
		\end{align*}
		For complex scalars the evaluations can be made real and nonnegative by
		multiplying each chosen vector by a scalar of modulus one. Balance $u,v$
		by Lemma~\ref{lem:balance}. For the resulting $s>0$ and common quotient
		$M=Q_X(u,sv)$, we have $\norm{u+sv}=M$ and $\norm{u-sv}=sM$. Therefore
		\begin{align*}
			(k^*-\varepsilon)\bigl(\norm{\varphi}+s\norm{\psi}\bigr)
			&\le\Real\bigl[(\varphi+\psi)(u)+s(\varphi-\psi)(v)\bigr]\\
			&=\Real\bigl[\varphi(u+sv)+\psi(u-sv)\bigr]\\
			&\le M\bigl(\norm{\varphi}+s\norm{\psi}\bigr).
		\end{align*}
		The error is proportional to the positive factor that is divided out, so
		$k^*\le\Jr(X)+\varepsilon$ even when the balancing parameter depends on
		$\varepsilon$. Letting $\varepsilon\downarrow0$ and taking the supremum
		gives $\Jr(X^*)\le\Jr(X)$.
	\end{proof}
	
	\section{Basic properties of the relative James constant}
	
	Before investigating the relationship between the relative
	James constant and other geometric constants, we establish
	some of its fundamental properties. These include its sharp
	universal bounds, attainment in finite-dimensional spaces,
	monotonicity with respect to subspaces and quotients,
	invariance under completion and bidualization, and stability
	under isomorphisms.
	
	\begin{proposition}\label{prop:range}
		For every nonzero normed space $X$,
		\begin{equation}\label{eq:range}
			\sqrt{2}\le\Jr(X)\le 2.
		\end{equation}
		The supremum in \eqref{eq:radial} can be restricted to
		$\sqrt{2}-1\le t\le1$. It is attained in every finite-dimensional $X$.
	\end{proposition}
	
	\begin{proof}
		The triangle inequality bounds the minimum in \eqref{eq:radial} by
		$1+\min\{t,t^{-1}\}\le2$. Take $u=v\in S_X$ and $t=\sqrt{2}-1$.
		Both quotients then equal $\sqrt{2}$. By Lemma~\ref{lem:balance}, the
		parameter can be restricted to $[\sqrt{2}-1,\sqrt{2}+1]$. Also
		$Q_X(x,y)=Q_X(y,-x)$, which interchanges $t$ and $1/t$ in the radial
		formula. This gives the smaller interval. In finite dimensions, the product
		of the two unit spheres and the closed parameter interval is compact, and
		the objective is continuous. Examples attaining both universal endpoints
		are given below.
	\end{proof}
	
	\begin{proposition}\label{prop:compare}
		For every nonzero normed space $X$,
		\begin{equation}\label{eq:compare}
			J(X)\le\Jr(X)\le\sqrt{2\CNJ(X)}.
		\end{equation}
		If the underlying real dimension is at least two, then
		\begin{equation}\label{eq:compare-j}
			\Jr(X)\le\sqrt{2J(X)}\le\frac{2+J(X)}{2}.
		\end{equation}
		In every dimension, $\Jr(X)\le\sqrt{2+J(X)}$.
	\end{proposition}
	
	\begin{proof}
		The lower comparison is the slice $t=1$. For $k=Q_X(x,y)$, square the two
		inequalities defining the minimum and add them to obtain
		\[
		k^2\bigl(\norm{x}^2+\norm{y}^2\bigr)
		\le \norm{x+y}^2+\norm{x-y}^2
		\le 2\CNJ(X)\bigl(\norm{x}^2+\norm{y}^2\bigr).
		\]
		Taking the supremum proves \eqref{eq:compare}. Recall that the classical James constant and the
		von Neumann--Jordan constant satisfy
		\[
		\frac{J(X)^2}{2}\leq\CNJ(X)\leq J(X)
		\]
		whenever the underlying real dimension of $X$
		is at least two; see
		\cite{alonso-martin-papini2008,takahashi,wang2010,
			yang-li2010,kato-takahashi2010}.
		It applies to general normed spaces by completion,
		since the suprema over normalized vectors and over nonzero pairs are
		unchanged on a dense isometric subspace. For complex $X$, both formulas
		are unchanged upon restriction of scalars to $\R$. The arithmetic--geometric
		mean inequality then gives \eqref{eq:compare-j}. Since $J(X)\le2$, we have
		$\sqrt{2J(X)}\le\sqrt{2+J(X)}$. In real dimension one, $J(X)=0$ and the
		parallelogram identity gives $\CNJ(X)=1$, so \eqref{eq:range} and
		\eqref{eq:compare} give $\Jr(X)=\sqrt{2}$.
	\end{proof}
	
	\begin{corollary}\label{cor:uns}
		A nonzero normed space $X$ is uniformly non-square if and only if
		$\Jr(X)<2$. If the underlying real dimension is at least two, then
		\begin{equation}\label{eq:gap}
			\tfrac12(2-J(X))\le 2-\Jr(X)\le 2-J(X).
		\end{equation}
		In particular, $X$ is uniformly non-square if and only if $X^*$ is.
	\end{corollary}
	
	\begin{proof}
		A norm is uniformly non-square if there is a $\delta>0$ such that
		$\min\{\norm{u+v},\norm{u-v}\}\le 2(1-\delta)$ for all $u,v\in S_X$.
		Thus the condition is equivalent to $J(X)<2$. Equations \eqref{eq:compare}
		and \eqref{eq:compare-j} give \eqref{eq:gap}, and the real one-dimensional
		case follows from the values in the preceding proof. The duality statement
		follows from Theorem~\ref{thm:dual}.
	\end{proof}
	
	There is also a direct description of the upper endpoint. If
	$Q_X(u_n,t_n v_n)\to2$ for unit vectors $u_n,v_n$ and positive $t_n$, the
	bound $1+\min\{t_n,t_n^{-1}\}$ forces $t_n\to1$. The reverse triangle
	inequality shows that the changes from replacing $t_n$ and $t_n^{-1}$ by
	$1$ in the two quotients tend to zero. Hence both $\norm{u_n+v_n}$ and
	$\norm{u_n-v_n}$ tend to $2$.
	Conversely, a sequence of unit pairs with both of these limits has
	$Q_X(u_n,v_n)\to2$. In finite dimensions the upper endpoint is therefore
	attained precisely when a unit pair has both output norms equal to $2$.

	Define the set of balanced pairs by
	\[
	\mathcal B_X=\left\{(x,y)\in(X\setminus\{0\})^2:
	\frac{\norm{x+y}}{\norm{x}}=\frac{\norm{x-y}}{\norm{y}}\right\}.
	\]
	Write $m(x,y)$ for the common quotient on $\mathcal B_X$. Define the
	reciprocal infimum--maximum quantity by
	\begin{equation}\label{eq:sr}
		\Sr(X)=\inf_{x,y\in X\setminus\{0\}}
		\max\left\{\frac{\norm{x+y}}{\norm{x}},
		\frac{\norm{x-y}}{\norm{y}}\right\}.
	\end{equation}
	The use of an infimum of a maximum is analogous to the classical
	Sch\"affer constant $S(X)=\inf_{u,v\in S_X}\max\{\norm{u+v},\norm{u-v}\}$,
	which satisfies $J(X)S(X)=2$ in real dimension at least two
	\cite[Theorem~2]{kato}.
	
	\begin{proposition}\label{prop:balanced-repr}
		For every nonzero normed space $X$,
		\begin{align}
			\Jr(X)&=\sup_{(x,y)\in\mathcal B_X}m(x,y),
			&\Sr(X)&=\inf_{(x,y)\in\mathcal B_X}m(x,y),\label{eq:balanced-repr}\\
			\Jr(X)\Sr(X)&=2,
			&\Sr(X)&=\Sr(X^*).\label{eq:product}
		\end{align}
		In addition, the restriction of the von Neumann--Jordan quotient to
		$\mathcal B_X$ gives
		\begin{equation}\label{eq:balanced-cnj}
			\frac{\Jr(X)^2}{2}=
			\sup_{(x,y)\in\mathcal B_X}
			\frac{\norm{x+y}^2+\norm{x-y}^2}{2(\norm{x}^2+\norm{y}^2)}.
		\end{equation}
	\end{proposition}
	
	\begin{proof}
		For each pair of unit directions, Lemma~\ref{lem:balance} gives a scaling
		that maximizes the minimum and minimizes the maximum. This proves
		\eqref{eq:balanced-repr}. The map $H(x,y)=(x+y,x-y)$ takes balanced pairs
		to balanced pairs. Indeed, if $m=m(x,y)$, then $m\ge1$ and both new inputs
		are nonzero. The new quotients are
		$2\norm{x}/\norm{x+y}=2/m$ and $2\norm{y}/\norm{x-y}=2/m$.
		Thus the set of balanced values is invariant under $m\mapsto2/m$, which
		proves the product identity. The dual equality for $\Sr$ follows from
		Theorem~\ref{thm:dual}. On a balanced pair the quotient in
		\eqref{eq:balanced-cnj} is exactly $m(x,y)^2/2$.
	\end{proof}

	\begin{theorem}
		\label{thm:inner-product}
		Let $X$ be a nonzero real or complex normed space.
		Then the following statements are equivalent:
		\begin{enumerate}
			\item The norm of $X$ is induced by an inner product.
			\item $\Jr(X)=\sqrt{2}$.
			\item $\Sr(X)=\sqrt{2}$.
			\item For every $(x,y)\in\mathcal B_X$,
			\[
			\frac{\norm{x+y}}{\norm{x}}
			=
			\frac{\norm{x-y}}{\norm{y}}
			=\sqrt{2}.
			\]
		\end{enumerate}
	\end{theorem}
	
	\begin{proof}
		$(1)\Rightarrow(2)$.
		If the norm of $X$ is induced by an inner product,
		then $\CNJ(X)=1$. Hence, by
		Propositions~\ref{prop:range} and \ref{prop:compare},
		\[
		\sqrt{2}\leq\Jr(X)
		\leq\sqrt{2\CNJ(X)}
		=\sqrt{2}.
		\]
		Consequently, $\Jr(X)=\sqrt{2}$.
		
		$(2)\Leftrightarrow(3)$ follows immediately from
		the identity
		\[
		\Jr(X)\Sr(X)=2
		\]
		established in Proposition~\ref{prop:balanced-repr}.
		
		$(2)\Rightarrow(4)$.
		Suppose that $\Jr(X)=\sqrt{2}$.
		Then $\Sr(X)=\sqrt{2}$.
		By the balanced-pair representations in
		Proposition~\ref{prop:balanced-repr}, for every
		$(x,y)\in\mathcal B_X$ we have
		\[
		\sqrt{2}=\Sr(X)
		\leq m(x,y)
		\leq\Jr(X)=\sqrt{2}.
		\]
		Thus $m(x,y)=\sqrt{2}$.
		
		$(4)\Rightarrow(1)$.
		Let $u,v\in S_X$ be arbitrary, and put
		\[
		x=u,\qquad y=\sqrt{2}v-u.
		\]
		Clearly, $y\neq0$ and
		\[
		\frac{\norm{x+y}}{\norm{x}}=\sqrt{2}.
		\]
		
		Set $w=y/\norm{y}$.
		By Lemma~\ref{lem:balance}, there exists a unique
		$t_0>0$ such that
		\[
		\norm{u+t_0w}
		=\norm{t_0^{-1}u-w}.
		\]
		By assumption $(4)$, their common value is $\sqrt{2}$.
		
		Moreover, the strict comparisons in the proof of
		Lemma~\ref{lem:balance} show that
		\[
		\norm{u+tw}<\sqrt{2}\quad (0<t<t_0)
		\]
		and
		\[
		\norm{u+tw}>\sqrt{2}\quad (t>t_0).
		\]
		Since
		\[
		\norm{u+\norm{y}w}=\norm{x+y}=\sqrt{2},
		\]
		we must have $t_0=\norm{y}$.
		Therefore, $(x,y)\in\mathcal B_X$ and
		\[
		\norm{x-y}=\sqrt{2}\norm{y}.
		\]
		
		Substituting the definitions of $x$ and $y$, we obtain
		\[
		\norm{2u-\sqrt{2}v}
		=\sqrt{2}\norm{\sqrt{2}v-u}.
		\]
		Dividing by $\sqrt{2}$ gives
		\[
		\norm{\sqrt{2}u-v}
		=\norm{\sqrt{2}v-u}.
		\]
		Replacing $v$ by $-v$, we conclude that
		\[
		\norm{\sqrt{2}u+v}
		=\norm{u+\sqrt{2}v}
		\qquad (u,v\in S_X).
		\]
		
		By homogeneity, this identity holds for every pair
		of vectors of equal norm. Lorch's characterization
		of inner product spaces \cite{lorch}, applied with
		the fixed parameter $\gamma=\sqrt{2}$, implies that
		the underlying real normed space is an inner product
		space. In the complex case, the parallelogram identity
		then yields a compatible complex inner product.
		Thus the norm of $X$ is induced by an inner product.
	\end{proof}
	
	It is worth emphasizing that the classical James constant
	does not characterize inner product spaces in general.
	Indeed, there exist non-Euclidean normed planes for which
	$J(X)=\sqrt{2}$. Komuro, Saito and Tanaka \cite{komuro2016ii}
	investigated the structure of such normed planes
	and provided several non-Euclidean examples.
	In contrast, the relative James constant
	attains its minimum value if and only if the norm is
	induced by an inner product.
	
	Thus the relative normalization not only restores exact
	duality but also strengthens the geometric information
	encoded by the classical minimum-based constant.
	\begin{corollary}\label{cor:schaffer-comparison}
		Let $X$ be a normed space whose underlying real dimension
		is at least two. Then
		\[
		1\leq \Sr(X)\leq\sqrt{2}.
		\]
		Moreover,
		\begin{equation}\label{eq:schaffer-comparison}
			\sqrt{\frac{2}{\CNJ(X)}}
			\leq \Sr(X)
			\leq \min\{S(X),S(X^*)\}.
		\end{equation}
	\end{corollary}
	
	\begin{proof}
		By Proposition~\ref{prop:balanced-repr},
		\[
		\Sr(X)=\frac{2}{\Jr(X)}.
		\]
		The universal bounds on $\Jr(X)$ yield
		$1\leq\Sr(X)\leq\sqrt{2}$.
		
		On the other hand, Proposition~\ref{prop:dual-comparison}
		gives
		\[
		\max\{J(X),J(X^*)\}
		\leq\Jr(X)\leq\sqrt{2\CNJ(X)}.
		\]
		Taking reciprocals and using the classical identities
		\[
		J(X)S(X)=2,\qquad J(X^*)S(X^*)=2,
		\]
		we obtain
		\[
		\begin{aligned}
			\sqrt{\frac{2}{\CNJ(X)}}
			&\leq\frac{2}{\Jr(X)}\\
			&\leq\min\left\{\frac{2}{J(X)},
			\frac{2}{J(X^*)}\right\}\\
			&=\min\{S(X),S(X^*)\}.
		\end{aligned}
		\]
		This completes the proof.
	\end{proof}

	\begin{corollary}
		\label{cor:sr-properties}
		Let $X$ be a nonzero normed space.
		Then the following statements hold:
		\begin{enumerate}
			\item
			\[
			1\leq\Sr(X)\leq\sqrt2.
			\]
			
			\item
			\[
			\Sr(X)=\sqrt2
			\quad\Longleftrightarrow\quad
			X\text{ is an inner product space}.
			\]
			
			\item
			\[
			\Sr(X)>1
			\quad\Longleftrightarrow\quad
			X\text{ is uniformly non-square}.
			\]

			\item The relative Sch\"affer constant is invariant
			under dualization, bidualization and completion:
			\[
			\Sr(X)=\Sr(X^*)=\Sr(X^{**})
			=\Sr(\widehat X).
			\]

		\end{enumerate}
	\end{corollary}

	\begin{proof}
		By Proposition~\ref{prop:balanced-repr}, we have
		\[
		\Sr(X)=\frac{2}{\Jr(X)}.
		\]
		Assertions (1)--(3) follow immediately from
		Proposition~\ref{prop:range},
		Theorem~\ref{thm:inner-product}, and
		Corollary~\ref{cor:uns}, respectively.
		
		By Theorem~\ref{thm:dual} and the canonical
		isometric identification of $(\widehat X)^*$ with $X^*$,
		we have
		\[
		\Jr(X)=\Jr(X^*)=\Jr(X^{**})=\Jr(\widehat X).
		\]
		The reciprocal identity then yields assertion (4).
	\end{proof}
	
	The relative James and Sch\"affer constants thus form
	a reciprocal pair of self-dual geometric invariants.
	While the relative James constant is nondecreasing
	under passage from a subspace to the ambient space,
	the relative Sch\"affer constant exhibits the opposite
	monotonicity. Their extremal values characterize
	inner product spaces and uniform non-squareness.

	Recall that two vectors $x,y\in X$ are said to be
	isosceles orthogonal, denoted by $x\perp_I y$, if
	\[
	\norm{x+y}=\norm{x-y}.
	\]
	For normed spaces of underlying real dimension at least
	two, the classical James and Sch\"affer constants admit
	representations in terms of isosceles orthogonal unit
	vectors; see \cite{gaolau-spheres,sain}.
	The representation of the James constant in terms of
	isosceles orthogonality also plays an important role
	in the study of its duality properties.
	In particular, Komuro, Saito and Tanaka
	\cite[Theorem~2.3]{komuro2018} established the formula
	\[
	J(X)=\sqrt{2}\norm{R(\pi/4)}_X
	\]
	for normed planes with $\pi/2$-rotation invariant norms,
	where $R(\theta)$ denotes the rotation operator through
	the angle $\theta$.
	This operator-norm representation provides a direct
	approach to the equality $J(X)=J(X^*)$ in this setting.
	
	In the relative setting, the equality of the two
	unnormalized output norms is replaced by the equality
	of their corresponding relative quotients.
	This motivates the following definition.
	
	\begin{definition}
		\label{def:relative-isosceles}
		For $x,y\in X\setminus\{0\}$, we say that $x$ and $y$
		are relatively isosceles orthogonal, denoted by
		$x\perp_{I,r}y$, if
		\[
		\frac{\norm{x+y}}{\norm{x}}
		=
		\frac{\norm{x-y}}{\norm{y}}.
		\]
	\end{definition}

	\begin{proposition}
		\label{prop:relative-isosceles}
		Let $X$ be a nonzero normed space.
		Then the following assertions hold:
		\begin{enumerate}
			\item For every $x,y\in X\setminus\{0\}$,
			there exists a unique $\lambda>0$ such that
			\[
			x\perp_{I,r}\lambda y.
			\]
			
			\item If $\norm{x}=\norm{y}$, then
			\[
			x\perp_{I,r}y
			\quad\Longleftrightarrow\quad
			x\perp_I y.
			\]
			
			\item For nonzero $x,y$,
			\[
			x\perp_{I,r}y
			\quad\Longleftrightarrow\quad
			y\perp_{I,r}(-x).
			\]
			
			\item
			\[
			x\perp_{I,r}y
			\quad\Longrightarrow\quad
			(x+y)\perp_{I,r}(x-y).
			\]
			
			\item We have the representations
			\[
			\Jr(X)=
			\sup_{x\perp_{I,r}y}
			\frac{\norm{x+y}}{\norm{x}}
			\]
			and
			\[
			\Sr(X)=
			\inf_{x\perp_{I,r}y}
			\frac{\norm{x+y}}{\norm{x}}.
			\]
		\end{enumerate}
	\end{proposition}
	
	\begin{proof}
		The first assertion follows from
		Lemma~\ref{lem:balance}, after normalizing $x$ and $y$.
		
		The second and third assertions follow directly from
		Definition~\ref{def:relative-isosceles}.
		
		For the fourth assertion, suppose that
		$x\perp_{I,r}y$ and denote the common relative
		quotient by $m$. Then
		\[
		\norm{x+y}=m\norm{x},
		\qquad
		\norm{x-y}=m\norm{y}.
		\]
		Consequently,
		\[
		\frac{\norm{(x+y)+(x-y)}}{\norm{x+y}}
		=\frac2m
		\]
		and
		\[
		\frac{\norm{(x+y)-(x-y)}}{\norm{x-y}}
		=\frac2m.
		\]
		Hence $(x+y)\perp_{I,r}(x-y)$.
		
		Finally, the last assertion is precisely the
		balanced-pair representation in
		Proposition~\ref{prop:balanced-repr}.
	\end{proof}
	\begin{theorem}
		\label{thm:isosceles-representation}
		Let $X$ be a nonzero normed space, and let
		\[
		\mathcal I_X=
		\{(p,q)\in X\times X:
		(p,q)\neq(0,0),\ p\perp_I q\}.
		\]
		For every $(p,q)\in\mathcal I_X$, there exists a
		unique number
		\[
		s_0=s_0(p,q)\in(-1,1)
		\]
		such that
		\begin{equation}\label{eq:isosceles-balance}
			\frac{\norm{p+s_0q}}{1+s_0}
			=
			\frac{\norm{q+s_0p}}{1-s_0}.
		\end{equation}
		Moreover,
		\[
		|s_0|\leq\sqrt2-1.
		\]
		Define
		\[
		K_X(p,q)=
		\frac{2\norm{p+q}}
		{\norm{p+s_0q}+\norm{q+s_0p}}.
		\]
		Then
		\begin{equation}\label{eq:jr-isosceles}
			\Jr(X)=\sup_{(p,q)\in\mathcal I_X}K_X(p,q)
		\end{equation}
		and
		\begin{equation}\label{eq:sr-isosceles}
			\Sr(X)=\inf_{(p,q)\in\mathcal I_X}K_X(p,q).
		\end{equation}
	\end{theorem}
	
	\begin{proof}
		Fix $(p,q)\in\mathcal I_X$. Since $p\perp_I q$,
		we have
		\[
		c:=\norm{p+q}=\norm{p-q}>0.
		\]
		Put
		\[
		u=\frac{p+q}{c},
		\qquad
		v=\frac{p-q}{c}.
		\]
		Then $u,v\in S_X$.
		
		By Lemma~\ref{lem:balance}, there exists a unique
		$t_0>0$ such that
		\[
		\norm{u+t_0v}
		=\norm{t_0^{-1}u-v}
		=m.
		\]
		Set
		\[
		s_0=\frac{1-t_0}{1+t_0}.
		\]
		Then $s_0\in(-1,1)$, and
		\[
		p+s_0q
		=\frac{c(1+s_0)}2(u+t_0v),
		\]
		whereas
		\[
		q+s_0p
		=\frac{c(1-s_0)}2(t_0^{-1}u-v).
		\]
		Consequently,
		\[
		\frac{\norm{p+s_0q}}{1+s_0}
		=
		\frac{\norm{q+s_0p}}{1-s_0}
		=\frac{cm}{2}.
		\]
		
		The transformation
		\[
		t_0\longmapsto\frac{1-t_0}{1+t_0}
		\]
		is a bijection from $(0,\infty)$ onto $(-1,1)$.
		Thus uniqueness follows from
		Lemma~\ref{lem:balance}.
		The estimate
		\[
		\sqrt2-1\leq t_0\leq\sqrt2+1
		\]
		also yields $|s_0|\leq\sqrt2-1$.
		
		Adding the two norm identities, we obtain
		\[
		\norm{p+s_0q}+\norm{q+s_0p}=cm.
		\]
		Therefore,
		\[
		K_X(p,q)=\frac2m.
		\]
		
		Conversely, every pair $u,v\in S_X$ arises from an
		isosceles orthogonal pair by setting
		\[
		p=\frac{u+v}{2},
		\qquad
		q=\frac{u-v}{2}.
		\]
		Hence, as $(p,q)$ ranges over $\mathcal I_X$,
		the associated values $m$ range over the balanced
		values appearing in
		Proposition~\ref{prop:balanced-repr}.
		
		It follows that
		\[
		\begin{aligned}
			\sup_{(p,q)\in\mathcal I_X}K_X(p,q)
			&=\frac2{\Sr(X)}
			=\Jr(X),
		\end{aligned}
		\]
		and similarly,
		\[
		\begin{aligned}
			\inf_{(p,q)\in\mathcal I_X}K_X(p,q)
			&=\frac2{\Jr(X)}
			=\Sr(X).
		\end{aligned}
		\]
		This completes the proof.
	\end{proof}\begin{corollary}
		\label{cor:isosceles-inner-product}
		A nonzero normed space $X$ is an inner product space
		if and only if
		\[
		K_X(p,q)=\sqrt2
		\]
		for every $(p,q)\in\mathcal I_X$.
	\end{corollary}
	
	\begin{proof}
		This follows immediately from
		Theorems~\ref{thm:inner-product} and
		\ref{thm:isosceles-representation}, together with
		the identity $\Jr(X)\Sr(X)=2$.
	\end{proof}

	In particular, Komuro, Saito and Tanaka
	\cite[Corollary~2.4]{komuro2018} showed that, among
	$\pi/2$-rotation invariant normed planes, the equality
	$J(X)=\sqrt{2}$ is equivalent to $\pi/4$-rotation
	invariance of the norm.
	Consequently, the classical James constant may attain
	the value $\sqrt{2}$ even in non-Euclidean normed planes,
	such as the regular octagonal normed plane.
	In contrast, the equality $\Jr(X)=\sqrt{2}$ completely
	characterizes inner product spaces.

	\section{Relations with other geometric constants}
	
	The relative James constant is closely related to several
	classical geometric constants of Banach spaces.
	In this section, we investigate its relationship with the
	James constant, the von Neumann--Jordan constant, the
	Sch\"affer constant, and the normal structure coefficient.
	These comparisons clarify the geometric meaning of the
	relative James constant and show how its self-duality
	provides simultaneous information about a space and its dual.
	
	\begin{proposition}
		\label{prop:dual-comparison}
		Let $X$ be a normed space whose underlying real dimension
		is at least two. Then
		\begin{equation}\label{eq:dual-comparison}
			\frac{\Jr(X)^2}{2}
			\leq\CNJ(X)
			\leq\min\{J(X),J(X^*)\}
			\leq\max\{J(X),J(X^*)\}
			\leq\Jr(X).
		\end{equation}
		In particular,
		\begin{equation}\label{eq:dual-discrepancy}
			|J(X)-J(X^*)|
			\leq \frac{\Jr(X)(2-\Jr(X))}{2}.
		\end{equation}
	\end{proposition}
	
	\begin{proof}
		By Proposition~\ref{prop:compare},
		\[
		J(X)\leq \Jr(X)\leq\sqrt{2\CNJ(X)}.
		\]
		Applying the same proposition to $X^*$ and using
		Theorem~\ref{thm:dual}, we obtain
		\[
		J(X^*)\leq \Jr(X^*)=\Jr(X).
		\]
		Moreover, the inequality $\CNJ(X)\leq J(X)$
		established by Takahashi and Kato \cite{takahashi},
		together with the self-duality of the von
		Neumann--Jordan constant, gives
		\[
		\CNJ(X)=\CNJ(X^*)
		\leq\min\{J(X),J(X^*)\}.
		\]
		This proves \eqref{eq:dual-comparison}.
		
		Consequently,
		\[
		\frac{\Jr(X)^2}{2}
		\leq\CNJ(X)
		\leq\min\{J(X),J(X^*)\}
		\leq\max\{J(X),J(X^*)\}
		\leq\Jr(X).
		\]
		It follows that
		\[
		\begin{aligned}
			|J(X)-J(X^*)|
			&\leq \Jr(X)-\frac{\Jr(X)^2}{2}\\
			&=\frac{\Jr(X)(2-\Jr(X))}{2}.
		\end{aligned}
		\]
		The proof is complete.
	\end{proof}

	Compared with the classical inequality
	$J(X)^2/2\leq\CNJ(X)\leq J(X)$,
	the relative James constant provides a potentially
	sharper lower bound for the von Neumann--Jordan
	constant. Moreover, the comparison
	\[
	\frac{\Jr(X)^2}{2}\leq\CNJ(X)\leq\Jr(X)
	\]
	is invariant under passage to the dual space,
	since both constants are self-dual.
	
	\begin{corollary}\label{cor:coincidence}
		Let $X$ be a nonzero normed space. If
		\[
		J(X)^2=2\CNJ(X),
		\]
		then
		\[
		J(X)=\Jr(X)=\sqrt{2\CNJ(X)}.
		\]
		More generally, if
		\[
		\max\{J(X),J(X^*)\}^2=2\CNJ(X),
		\]
		then
		\[
		\Jr(X)=\max\{J(X),J(X^*)\}
		=\sqrt{2\CNJ(X)}.
		\]
	\end{corollary}
	
	\begin{proof}
		The assertions follow immediately from
		Proposition~\ref{prop:compare},
		Theorem~\ref{thm:dual}, and the identity
		$\CNJ(X)=\CNJ(X^*)$.
	\end{proof}
	
	Corollary~\ref{cor:coincidence} gives a sufficient
	condition under which the relaxation of the equal-length
	restriction does not increase the value of the classical
	James constant. In particular, it explains the coincidence
	of the relative and classical James constants in many
	classical spaces, including the Lebesgue and sequence
	spaces considered below.

	Another important geometric invariant in Banach space
	theory is the normal structure coefficient $N(X)$.
	For a Banach space $X$, it is defined by
	\[
	N(X)=\inf_C\frac{\operatorname{diam}(C)}{r(C)},
	\]
	where the infimum is taken over all nonempty bounded
	closed convex subsets $C$ of $X$ with positive diameter,
	and
	\[
	r(C)=\inf_{x\in C}\sup_{y\in C}\norm{x-y}
	\]
	is the Chebyshev radius of $C$ relative to itself.
	Recall that $X$ has uniform normal structure if
	$N(X)>1$.
	
	The relationship between the James constant and the
	normal structure coefficient provides a further
	application of the relative James constant.
	
	\begin{proposition}\label{prop:normal-structure}
		Let $X$ be a Banach space whose underlying real dimension
		is at least two. Then
		\begin{equation}\label{eq:normal-structure}
			\begin{aligned}
				\min\{N(X),N(X^*)\}
				\geq \Jr(X)+1
				-\sqrt{(\Jr(X)+1)^2-4}.
			\end{aligned}
		\end{equation}
		In particular, if
		\[
		\Jr(X)<\frac32,
		\]
		then both $X$ and $X^*$ have uniform normal structure
		and hence the fixed point property for nonexpansive
		mappings on nonempty bounded closed convex subsets.
	\end{proposition}
	
	\begin{proof}
		By the estimate of Prus, as recorded in
		\cite[Equation~(4.1)]{kato}, we have
		\[
		N(X)\geq J(X)+1-\sqrt{(J(X)+1)^2-4}.
		\]
		Consider the function
		\[
		F(t)=t+1-\sqrt{(t+1)^2-4},
		\qquad t>1.
		\]
		Since $F$ is decreasing and $J(X)\leq\Jr(X)$,
		we obtain
		\[
		N(X)\geq F(J(X))\geq F(\Jr(X)).
		\]
		Similarly,
		\[
		N(X^*)\geq F(\Jr(X^*))
		=F(\Jr(X)).
		\]
		This proves \eqref{eq:normal-structure}.
		
		Since $F(3/2)=1$, the condition $\Jr(X)<3/2$
		implies
		\[
		\min\{N(X),N(X^*)\}>1.
		\]
		Therefore, both $X$ and $X^*$ have uniform normal
		structure and consequently the fixed point property.
	\end{proof}

	\section{The Dunkl--Williams constant and duality}
	\label{sec:dw}
	
	Jim\'enez-Melado, Llorens-Fuster and Mazcu\~n\'an-Navarro
	\cite[Section~1]{jimenez} defined the Dunkl--Williams constant
	of a nonzero normed space $X$ by
	\begin{equation}\label{eq:dw}
		DW(X)=
		\sup_{\substack{x,y\in X\setminus\{0\}\\x\neq y}}
		\frac{\norm{x}+\norm{y}}{\norm{x-y}}
		\norm{\frac{x}{\norm{x}}-\frac{y}{\norm{y}}}.
	\end{equation}
	Taking $y=-x$ gives $DW(X)\geq 2$, and the Dunkl--Williams
	inequality \cite{dunkl-williams} gives $DW(X)\leq 4$.
	Dunkl and Williams also showed that $DW(X)=2$ when the norm of $X$
	is induced by an inner product. The converse is due to Kirk and
	Smiley \cite{kirk-smiley}.
	
	Writing $x=\norm{x}u$ and $y=\norm{y}v$, and interchanging
	$x$ and $y$ if necessary, we obtain the equivalent
	representation
	\begin{equation}\label{eq:dw-radial}
		DW(X)=
		\sup_{\substack{u,v\in S_X,\ 0<t\leq1\\u-tv\neq0}}
		\frac{(1+t)\norm{u-v}}{\norm{u-tv}}.
	\end{equation}
	
	The appearance of a radial parameter in
	\eqref{eq:dw-radial} suggests a connection with the
	relative normalization employed in the definition of
	the relative James constant.

	\begin{lemma}
		\label{lem:dw-projection}
		Let $X$ be a nonzero real normed space.
		Suppose that $u\in S_X$ and $f\in S_{X^*}$ satisfy
		$f(u)=1$. Define
		\[
		P_{u,f}(h)=h-f(h)u,\qquad h\in X.
		\]
		Then
		\begin{equation}\label{eq:dw-projection}
			2\norm{P_{u,f}}\leq DW(X).
		\end{equation}
	\end{lemma}
	
	\begin{proof}
		Fix $h\in X\setminus\{0\}$ and consider the convex
		function
		\[
		g(s)=\norm{u+sh},\qquad s\in\R.
		\]
		Let $g'_-(0)$ and $g'_+(0)$ denote its left and right
		derivatives at zero, respectively.
		
		Since $f$ is a norming functional of $u$, we have
		\[
		g(s)\geq f(u+sh)=1+sf(h).
		\]
		Consequently,
		\[
		g'_-(0)\leq f(h)\leq g'_+(0).
		\]
		
		Applying the definition of $DW(X)$ to the pair
		$(u+sh,u)$, we obtain, for sufficiently small
		nonzero $s$,
		\[
		DW(X)\geq
		\frac{g(s)+1}{g(s)}
		\frac{\norm{h-\frac{g(s)-1}{s}u}}{\norm{h}}.
		\]
		Letting $s$ tend to zero from the positive and negative
		sides, respectively, gives
		\[
		DW(X)\geq
		\frac{2\norm{h-g'_+(0)u}}{\norm{h}}
		\]
		and
		\[
		DW(X)\geq
		\frac{2\norm{h-g'_-(0)u}}{\norm{h}}.
		\]
		
		By convexity of the function
		$a\mapsto\norm{h-au}$, it follows that
		\[
		2\norm{h-f(h)u}\leq DW(X)\norm{h}.
		\]
		Taking the supremum over all nonzero $h$ proves
		\eqref{eq:dw-projection}.
	\end{proof}
	
	\begin{lemma}
		\label{lem:dw-continuity}
		Let $E$ be a nonzero finite-dimensional real vector
		space, and let $\norm{\cdot}_n$ and $\norm{\cdot}$
		be norms on $E$ such that
		\[
		(1-\varepsilon_n)\norm{x}
		\leq\norm{x}_n
		\leq(1+\varepsilon_n)\norm{x},
		\qquad x\in E,
		\]
		where $\varepsilon_n\to0$. Then
		\[
		DW(E,\norm{\cdot}_n)
		\longrightarrow DW(E,\norm{\cdot}).
		\]
	\end{lemma}
	
	\begin{proof}
		Write
		\[
		D_n=DW(E,\norm{\cdot}_n),
		\qquad D=DW(E,\norm{\cdot}).
		\]
		For every fixed admissible pair in \eqref{eq:dw},
		the corresponding quotient for $\norm{\cdot}_n$
		converges to that for $\norm{\cdot}$. Hence
		\[
		D\leq\liminf_{n\to\infty}D_n.
		\]
		
		For the reverse inequality, passing to a subsequence
		if necessary, assume that
		\[
		D_n\longrightarrow\limsup_{j\to\infty}D_j.
		\]
		Choose vectors $u_n,v_n$ and numbers $0<t_n\leq1$
		such that
		\[
		\norm{u_n}_n=\norm{v_n}_n=1
		\]
		and
		\[
		D_n-\frac1n
		\leq
		\frac{(1+t_n)\norm{u_n-v_n}_n}
		{\norm{u_n-t_nv_n}_n}.
		\]
		By finite-dimensional compactness, we may assume that
		\[
		u_n\to u,\qquad v_n\to v,\qquad t_n\to t,
		\]
		where $u,v\in S_E$ and $0\leq t\leq1$.
		
		If $u-tv\neq0$, passage to the limit gives
		\[
		\limsup_{n\to\infty}D_n\leq D.
		\]
		Here the endpoint $t=0$ causes no difficulty, since
		$\norm{u-v}\leq2\leq D$.
		
		It remains to consider the singular case $u=v$ and
		$t=1$. Put
		\[
		h_n=\frac{u_n-t_nv_n}
		{\norm{u_n-t_nv_n}_n},
		\qquad
		a_n=\frac{1-t_n}
		{\norm{u_n-t_nv_n}_n}.
		\]
		Then $\norm{h_n}_n=1$ and $0\leq a_n\leq1$.
		
		Choose norming functionals $f_n$ and $g_n$ of $u_n$
		and $v_n$, respectively, with respect to
		$\norm{\cdot}_n$. The supporting inequalities give
		\[
		g_n(h_n)\leq a_n\leq f_n(h_n).
		\]
		Thus there exists a convex combination $p_n$ of
		$f_n$ and $g_n$ such that
		\[
		p_n(h_n)=a_n.
		\]
		
		Passing to a further subsequence, we may assume that
		\[
		h_n\to h,\qquad p_n\to p,\qquad a_n\to a.
		\]
		The uniform equivalence of the norms and the norming
		conditions imply
		\[
		\norm{h}=1,\qquad
		\norm{p}=p(u)=1,\qquad a=p(h).
		\]
		
		Since
		\[
		u_n-v_n
		=(u_n-t_nv_n)-(1-t_n)v_n,
		\]
		we have
		\[
		\frac{(1+t_n)\norm{u_n-v_n}_n}
		{\norm{u_n-t_nv_n}_n}
		=(1+t_n)\norm{h_n-a_nv_n}_n.
		\]
		Taking the limit and applying
		Lemma~\ref{lem:dw-projection}, we obtain
		\[
		\begin{aligned}
			\limsup_{n\to\infty}D_n
			&\leq2\norm{h-p(h)u}\\
			&\leq D.
		\end{aligned}
		\]
		This completes the proof.
	\end{proof}
	
	\begin{theorem}
		\label{thm:dw-duality}
		For every nonzero real or complex normed space $X$,
		\begin{equation}\label{eq:dw-duality}
			DW(X)=DW(X^*).
		\end{equation}
	\end{theorem}
	
	\begin{proof}
		We first consider a finite-dimensional real normed
		space $X$ whose norm is smooth away from the origin.
		Put $D=DW(X)$.
		
		If $D=2$, then $D\leq DW(X^*)$ is immediate.
		Assume that $D>2$. By \eqref{eq:dw-radial}, there
		exist $u_n,v_n\in S_X$ and $0<t_n\leq1$ such that
		\[
		\frac{(1+t_n)\norm{u_n-v_n}}
		{\norm{u_n-t_nv_n}}
		\longrightarrow D.
		\]
		Passing to a subsequence, we may suppose that
		\[
		u_n\to u,\qquad v_n\to v,\qquad t_n\to t.
		\]
		
		\smallskip
		\noindent
		\textit{Case 1: $u-tv\neq0$.}
		
		Since $D>2$, the limiting parameter satisfies
		$0<t<1$, and $u\neq v$. We therefore have
		\[
		D=\frac{(1+t)\norm{u-v}}{\norm{u-tv}}.
		\]
		Let $f,g\in S_{X^*}$ be the norming functionals of
		$u-v$ and $u-tv$, respectively. Write
		\[
		A=\norm{u-v},\qquad B=\norm{u-tv}.
		\]
		Then
		\[
		(1+t)A=DB.
		\]
		
		Let $u^*,v^*\in S_{X^*}$ be the norming functionals
		of $u$ and $v$, respectively.
		Consider the function
		\[
		F(a,b,s)=(1+s)f(a-b)-D\norm{a-sb},
		\]
		where $a,b\in S_X$ and $0<s<1$.
		
		By the definition of $D$, we have $F(a,b,s)\leq0$,
		and
		\[
		F(u,v,t)=0.
		\]
		Thus $(u,v,t)$ is a maximum point of $F$.
		
		Differentiating with respect to $s$ gives
		\[
		A+Dg(v)=0.
		\]
		Since $g(u-tv)=B$, we obtain
		\begin{equation}\label{eq:dw-g-values}
			g(v)=-\frac{A}{D},
			\qquad
			g(u)=\frac{A}{D}.
		\end{equation}
		
		Next, differentiating along the tangent spaces to
		$S_X$ at $u$ and $v$, respectively, yields
		\[
		(1+t)f-Dg=\alpha u^*
		\]
		and
		\[
		-(1+t)f+Dtg=\beta v^*
		\]
		for some real numbers $\alpha,\beta$.
		
		Evaluating the first identity at $u$ and the second
		at $v$, and using \eqref{eq:dw-g-values}, we find
		\[
		\alpha=tf(u)+f(v),
		\qquad
		\beta=-tf(u)-f(v)=-\alpha.
		\]
		Therefore,
		\begin{align}
			\alpha u^*&=(1+t)f-Dg,
			\label{eq:dw-stationary-u}\\
			\alpha v^*&=(1+t)f-Dtg.
			\label{eq:dw-stationary-v}
		\end{align}
		Notice that $\alpha\neq0$, since otherwise subtraction
		of these identities would imply $D(1-t)g=0$.
		
		Subtracting \eqref{eq:dw-stationary-u} from
		\eqref{eq:dw-stationary-v}, we obtain
		\[
		\alpha(v^*-u^*)=D(1-t)g.
		\]
		Moreover,
		\[
		\alpha(v^*-tu^*)=(1-t^2)f.
		\]
		Since $\norm{f}=\norm{g}=1$, it follows that
		\[
		\norm{v^*-u^*}
		=\frac{D(1-t)}{|\alpha|}
		\]
		and
		\[
		\norm{v^*-tu^*}
		=\frac{1-t^2}{|\alpha|}.
		\]
		Consequently,
		\[
		\begin{aligned}
			DW(X^*)
			&\geq
			\frac{(1+t)\norm{v^*-u^*}}
			{\norm{v^*-tu^*}}\\
			&=D.
		\end{aligned}
		\]
		
		\smallskip
		\noindent
		\textit{Case 2: $u=v$ and $t=1$.}
		
		As in the singular case of
		Lemma~\ref{lem:dw-continuity}, there exist $h\in S_X$
		and a norming functional $p\in S_{X^*}$ of $u$ such
		that
		\[
		D=2\norm{h-p(h)u}.
		\]
		Let
		\[
		P=I_X-u\otimes p.
		\]
		Then
		\[
		D\leq2\norm{P}=2\norm{P^*}.
		\]
		
		If $\iota_X:X\to X^{**}$ denotes the canonical
		isometric embedding, then
		\[
		P^*=I_{X^*}-p\otimes\iota_X(u).
		\]
		Since $\iota_X(u)(p)=1$, applying
		Lemma~\ref{lem:dw-projection} to $X^*$ gives
		\[
		2\norm{P^*}\leq DW(X^*).
		\]
		Hence again $D\leq DW(X^*)$.
		
		We have proved that
		\[
		DW(X)\leq DW(X^*)
		\]
		for every finite-dimensional smooth real normed space.
		
		\smallskip
		\noindent
		\textit{Case 3: General finite-dimensional real
			normed spaces.}
		
		Every norm on a finite-dimensional real vector space
		can be approximated uniformly, in the multiplicative
		sense of Lemma~\ref{lem:dw-continuity}, by smooth and
		strictly convex norms.
		
		For completeness, one may choose finite norming
		families of linear functionals $\{f_1,\ldots,f_m\}$
		and approximate the corresponding maximum norm by
		norms of the form
		\[
		x\longmapsto
		\left(\sum_{j=1}^{m}|f_j(x)|^p\right)^{1/p},
		\qquad p>1.
		\]
		
		For each smooth and strictly convex approximating
		norm, the dual norm is smooth as well.
		Applying the preceding cases to the space and its
		dual, and using finite-dimensional reflexivity,
		gives equality of their Dunkl--Williams constants.
		
		The dual norms converge multiplicatively to the
		original dual norm. Therefore,
		Lemma~\ref{lem:dw-continuity}, applied both to the
		original space and to its dual, yields
		\[
		DW(X)=DW(X^*)
		\]
		for every finite-dimensional real normed space.
		
		\smallskip
		\noindent
		\textit{Case 4: Arbitrary real normed spaces.}
		
		Fix distinct nonzero functionals $f,g\in X^*$ and
		put
		\[
		w=\frac{f}{\norm{f}}-\frac{g}{\norm{g}}.
		\]
		Using approximately norming vectors for
		$f,g,f-g$, and $w$, we can choose finite-dimensional
		subspaces $E_n$ of $X$ such that
		\[
		\begin{aligned}
			\norm{f|_{E_n}}&\to\norm{f},\\
			\norm{g|_{E_n}}&\to\norm{g},\\
			\norm{(f-g)|_{E_n}}&\to\norm{f-g},\\
			\norm{w|_{E_n}}&\to\norm{w}.
		\end{aligned}
		\]
		
		It follows that
		\[
		\begin{aligned}
			&\frac{\norm{f}+\norm{g}}{\norm{f-g}}
			\norm{\frac{f}{\norm{f}}-\frac{g}{\norm{g}}}\\
			&\qquad\leq
			\limsup_{n\to\infty}DW(E_n^*)\\
			&\qquad=
			\limsup_{n\to\infty}DW(E_n)
			\leq DW(X).
		\end{aligned}
		\]
		The equality follows from the finite-dimensional
		case, and the last inequality follows from
		subspace monotonicity.
		
		Taking the supremum over $f$ and $g$, we obtain
		\[
		DW(X^*)\leq DW(X).
		\]
		
		Applying this inequality to $X^*$ gives
		\[
		DW(X^{**})\leq DW(X^*).
		\]
		On the other hand, the canonical isometric embedding
		of $X$ into $X^{**}$ implies
		\[
		DW(X)\leq DW(X^{**}).
		\]
		Combining these inequalities proves
		\[
		DW(X)\leq DW(X^{**})
		\leq DW(X^*)\leq DW(X).
		\]
		
		\smallskip
		\noindent
		\textit{Case 5: Complex normed spaces.}
		
		Let $X_{\R}$ denote the underlying real normed space
		of $X$. Clearly,
		\[
		DW(X)=DW(X_{\R}).
		\]
		Furthermore, the map
		\[
		X^*\longrightarrow (X_{\R})^*,
		\qquad f\longmapsto\Real f,
		\]
		is a real-linear isometric isomorphism.
		Applying the real result, we obtain
		\[
		\begin{aligned}
			DW(X)
			&=DW(X_{\R})\\
			&=DW((X_{\R})^*)\\
			&=DW(X^*).
		\end{aligned}
		\]
		The proof is complete.
	\end{proof}
	
	\begin{remark}
		In their recent paper on the Dunkl--Williams constant,
		Alonso and Mart\'in \cite{alonso-martin} observed that,
		although equality of the Dunkl--Williams constants
		of certain pairs of dual spaces was known, the general
		validity of
		\[
		DW(X)=DW(X^*)
		\]
		remained unresolved.
		
		Theorem~\ref{thm:dw-duality} provides an affirmative
		answer to the question stated in their paper.
		Together with Theorem~\ref{thm:dual} and
		Proposition~\ref{prop:balanced-repr}, it shows that
		the relative James constant, the relative
		Sch\"affer constant, and the Dunkl--Williams constant
		are all invariant under passage to the dual space.
		
		Although the proofs involve different extremal
		arguments, relative normalization and the pairing
		between a space and its dual play essential roles
		in these duality equalities.
	\end{remark}

	\begin{proposition}
		\label{prop:dw-jr}
		Let $X$ be a nonzero normed space. Then
		\begin{equation}\label{eq:dw-jr}
			\begin{aligned}
				2\leq DW(X)=DW(X^*)
				&\leq2+\min\{J(X),J(X^*)\}\\
				&\leq2+\Jr(X)
				\leq4.
			\end{aligned}
		\end{equation}
		In particular,
		\begin{equation}\label{eq:dw-gap}
			4-DW(X)\geq2-\Jr(X).
		\end{equation}
	\end{proposition}
	
	\begin{proof}
		Jim\'enez-Melado, Llorens-Fuster and
		Mazcu\~n\'an-Navarro \cite[Theorem~4]{jimenez}
		proved that
		\[
		DW(X)\leq2+J(X).
		\]
		For incomplete normed spaces, the same inequality
		follows by passing to the completion, since both
		constants are unchanged on a dense isometric
		subspace.
		
		Applying the same inequality to $X^*$, and using
		Theorem~\ref{thm:dw-duality}, we obtain
		\[
		DW(X)=DW(X^*)\leq2+J(X^*).
		\]
		Hence
		\[
		DW(X)\leq2+\min\{J(X),J(X^*)\}.
		\]
		
		By Proposition~\ref{prop:compare} and
		Theorem~\ref{thm:dual},
		\[
		\max\{J(X),J(X^*)\}\leq\Jr(X).
		\]
		Together with $\Jr(X)\leq2$, this proves
		\eqref{eq:dw-jr}. Rearrangement yields
		\eqref{eq:dw-gap}.
	\end{proof}
	
	\begin{corollary}
		\label{cor:dw-characterization}
		Let $X$ be a nonzero normed space. Then
		\[
		\begin{aligned}
			\Jr(X)=\sqrt2
			&\Longleftrightarrow DW(X)=2\\
			&\Longleftrightarrow
			X\text{ is an inner product space}.
		\end{aligned}
		\]
		Moreover,
		\[
		\begin{aligned}
			\Jr(X)<2
			&\Longleftrightarrow DW(X)<4\\
			&\Longleftrightarrow
			X\text{ is uniformly non-square}.
		\end{aligned}
		\]
	\end{corollary}
	
	\begin{proof}
		The first equivalence follows from
		Theorem~\ref{thm:inner-product} and the classical
		characterization of inner product spaces in terms
		of the Dunkl--Williams constant.
		
		The second equivalence follows from
		Corollary~\ref{cor:uns} and the characterization
		of uniform non-squareness by the inequality
		$DW(X)<4$; see \cite{jimenez}.
	\end{proof}
	\section{Examples}

	\begin{example}\label{ex:lp}
		For $1\le p\le\infty$, and for $X=L^p[0,1]$, $\ell^p$, or $\ell_p^n$
		with $n\ge2$, over either scalar field,
		\begin{equation}\label{eq:lp}
			\Jr(X)=J(X)=2^{\max\{1/p,\,1-1/p\}},\qquad 1/\infty=0.
		\end{equation}
		The von Neumann--Jordan formula for these spaces is
		$\CNJ(X)=2^{|2/p-1|}$ \cite{clarkson,katomiyazaki}, so
		\eqref{eq:compare} gives the upper bound. For the lower bound, choose
		unit vectors $a,b$ with disjoint supports. When $1\le p\le2$, take
		$u=a$ and $v=b$, which give $\norm{u+v}=\norm{u-v}=2^{1/p}$.
		When $2\le p\le\infty$, take $u=2^{-1/p}(a+b)$ and
		$v=2^{-1/p}(a-b)$. Both have norm one and both output norms equal
		$2^{1-1/p}$. These are unit pairs, so the same lower bound holds for
		$J(X)$. In particular, the nonreflexive spaces $\ell^1$ and $\ell^\infty$
		both have relative James constant $2$. The space $c_0$ also has constant
		$2$, since its first two coordinates form an isometric copy of
		$\ell_\infty^2$. As $p$ ranges from $1$ to $2$, the planes $\ell_p^2$
		realize every value in the sharp interval $[\sqrt{2},2]$.
	\end{example}

	\begin{example}
		\label{ex:strict-inequality}
		Let $X=\R^2$ be equipped with the Day--James norm
		defined by
		\[
		\norm{(a,b)}_X=
		\begin{cases}
			\sqrt{a^2+b^2}, & ab\geq 0,\\
			|a|+|b|,       & ab<0.
		\end{cases}
		\]
		Kato, Maligranda and Takahashi \cite[Example~2]{kato}
		showed that
		\[
		J(X)=\sqrt{\frac{8}{3}}.
		\]
		
		To estimate the relative James constant, take
		\[
		x=(0,1),\qquad y=\left(-\frac{5}{7},0\right).
		\]
		Then
		\[
		\norm{x}_X=1,\qquad
		\norm{y}_X=\frac{5}{7},
		\]
		and
		\[
		\norm{x+y}_X=\frac{12}{7},\qquad
		\norm{x-y}_X=\frac{\sqrt{74}}{7}.
		\]
		Consequently, by the definition of the relative
		James constant, we obtain
		\[
		\begin{aligned}
			\Jr(X)
			&\geq
			\min\left\{
			\frac{\norm{x+y}_X}{\norm{x}_X},
			\frac{\norm{x-y}_X}{\norm{y}_X}
			\right\}\\
			&=\min\left\{
			\frac{12}{7},\frac{\sqrt{74}}{5}
			\right\}\\
			&=\frac{12}{7}\\
			&>\sqrt{\frac{8}{3}}=J(X).
		\end{aligned}
		\]
		Therefore,
		\[
		\Jr(X)>J(X).
		\]
		This example demonstrates that the relative James
		constant is genuinely distinct from the classical
		James constant, even in two-dimensional normed spaces.
	\end{example}
	
	The preceding example shows that relaxing the equal-length
	restriction in the definition of the classical James
	constant may strictly increase its value.
	More importantly, although the relative James constant
	retains the minimum structure of the classical James
	constant, it possesses the exact duality property
	\[
	\Jr(X)=\Jr(X^*),
	\]
	which fails in general for the classical James constant.
	Thus, the relative normalization produces a genuinely
	different geometric invariant rather than merely an
	equivalent formulation of the James constant.
	
	\begin{corollary}\label{ex:dayjames}
		Let $X$ be the Day--James plane considered in
		Example~\ref{ex:strict-inequality}.
		Then $\Jr(X)$ is the unique root $m\in(\varphi,2)$ of
		\[
		m^3(2-m)=2(m-1).
		\]
	\end{corollary}
	
	\begin{proof}
		The Day--James norm can be written as
		\[
		\norm{(a,b)}_X
		=\max\{\sqrt{a^2+b^2},|a-b|\}.
		\]
		The orthogonal transformation
		\[
		T(a,b)=
		\left(\frac{a-b}{\sqrt2},
		\frac{a+b}{\sqrt2}\right)
		\]
		identifies $X$ isometrically with the
		Bana\'s--Fr\k{a}czek space $X_{\sqrt2}$.
		Since $\sqrt2>\sqrt5-1$,
		Proposition~\ref{prop:banas-fraczek}
		gives the desired conclusion.
	\end{proof}
	
	This sharpens the lower bound obtained in
	Example~\ref{ex:strict-inequality}
	by providing the exact value of the relative
	James constant of the Day--James plane.

	\begin{example}\label{prop:dodecagon}
		Let $X=(\R^2,\norm{\cdot}_P)$ be the normed plane
		whose unit ball is the regular dodecagon
		\[
		P=\operatorname{conv}\{p_k:0\leq k\leq11\},
		\qquad
		p_k=\left(\cos\frac{k\pi}{6},
		\sin\frac{k\pi}{6}\right).
		\]
		Then
		\begin{align}
			\Jr(X)&=J(X)=2(\sqrt3-1),
			\label{eq:dodecagon-jr}\\
			\Sr(X)&=\frac{\sqrt3+1}{2}.
			\label{eq:dodecagon-sr}
		\end{align}
	\end{example}
	
	\begin{proof}
		Since the circumradius and inradius of $P$ are
		$1$ and $\cos(\pi/12)$, respectively, we have
		\begin{equation}\label{eq:dodecagon-equivalence}
			\norm{z}_2\leq\norm{z}_P
			\leq\frac{\norm{z}_2}{\cos(\pi/12)}
			\qquad(z\in\R^2).
		\end{equation}
		Together with the Euclidean parallelogram identity,
		this yields
		\[
		\CNJ(X)\leq\frac{1}{\cos^2(\pi/12)}.
		\]
		Hence, by Proposition~\ref{prop:compare},
		\[
		J(X)\leq\Jr(X)\leq\sqrt{2\CNJ(X)}
		\leq\frac{\sqrt2}{\cos(\pi/12)}.
		\]
		
		On the other hand, take $u=p_0=(1,0)$ and
		$v=p_3=(0,1)$. Since $u,v\in S_X$ and the rays
		through $u+v$ and $u-v$ pass through edge midpoints
		of $P$, we obtain
		\[
		\norm{u+v}_P=\norm{u-v}_P
		=\frac{\sqrt2}{\cos(\pi/12)}.
		\]
		Consequently, all the preceding inequalities
		are equalities, and
		\[
		\Jr(X)=J(X)
		=\frac{\sqrt2}{\cos(\pi/12)}
		=2(\sqrt3-1).
		\]
		The reciprocal identity then gives
		\[
		\Sr(X)=\frac{2}{\Jr(X)}
		=\frac{\sqrt3+1}{2}.
		\]
	\end{proof}
	
	The proof also shows that
	\[
	\CNJ(X)=\frac{1}{\cos^2(\pi/12)}
	=4(2-\sqrt3).
	\]
	Moreover, Alonso and Mart\'in
	\cite[Example~4]{alonso-martin} obtained
	$DW(X)=8(2-\sqrt3)$ for this norm. Thus
	\[
	DW(X)=\Jr(X)^2=J(X)^2=2\CNJ(X).
	\]

	\begin{example}\label{prop:banas-fraczek}
		For $\lambda\geq1$, consider the Bana\'s--Fr\k{a}czek
		space $X_\lambda=(\R^2,\norm{\cdot}_\lambda)$, where
		\[
		\norm{(a,b)}_\lambda
		=\max\{\lambda|a|,\sqrt{a^2+b^2}\}.
		\]
		Put $\varphi=(1+\sqrt5)/2$ and $\lambda_0=\sqrt5-1$.
		Then
		\begin{equation}\label{eq:banas-fraczek}
			\Jr(X_\lambda)=
			\begin{cases}
				\sqrt2, & \lambda=1,\\
				r_\lambda, & 1<\lambda\leq\lambda_0,\\
				s_\lambda, & \lambda>\lambda_0,
			\end{cases}
		\end{equation}
		where $r_\lambda$ is the unique root in
		$(\sqrt2,\varphi]$ of
		\begin{equation}\label{eq:banas-cubic}
			r^3-r^2-(1+\lambda)r+2=0,
		\end{equation}
		and $s_\lambda$ is the unique root in
		$(\varphi,2)$ of
		\begin{equation}\label{eq:banas-quartic}
			\lambda^2s^3(2-s)=4(s-1).
		\end{equation}
	\end{example}
	
	\begin{proof}
		The case $\lambda=1$ is immediate.
		Let $\lambda>1$ and put
		\[
		c=\lambda^{-1},\qquad d=\sqrt{1-c^2},
		\qquad m=\Jr(X_\lambda).
		\]
		The unit vectors
		\[
		u_0=\frac{(c,1)}{\sqrt{1+c^2}},
		\qquad
		v_0=\frac{(c,-1)}{\sqrt{1+c^2}}
		\]
		give $m\geq2/\sqrt{1+c^2}>\sqrt2$.
		
		By attainment and Lemma~\ref{lem:balance},
		there exist $u,v\in S_{X_\lambda}$ and $t>0$
		such that
		\[
		\norm{u+tv}_\lambda=m,\qquad
		\norm{u-tv}_\lambda=mt.
		\]
		Since $m>\sqrt2$, the two output norms cannot
		be realized by the same component of
		$\norm{\cdot}_\lambda$, by the parallelogram identity.
		Using the symmetry $(x,y)\mapsto(y,-x)$
		and a simultaneous change of signs, we may assume
		\[
		u_1+tv_1=cm,\qquad \norm{u-tv}_2=mt.
		\]
		The Euclidean parallelogram identity yields
		\[
		\frac{4}{1+c^2}\leq m^2
		\leq\frac{2(1+t^2)}{c^2+t^2},
		\]
		and hence $t\leq1$.
		
		Writing $a=u_1$, $b=v_1$ and $k=cm$, we have
		$0<a,b\leq c$ and $t=(k-a)/b$.
		Replacing the second coordinates by their largest
		admissible magnitudes with opposite signs, we may take
		\[
		u=(a,\sqrt{1-a^2}),\qquad
		v=(b,-\sqrt{1-b^2}).
		\]
		With $h=k-a$, put
		\[
		F(a,b)=\norm{t^{-1}u-v}_2^2
		=1+A(a)b^2+2B(a)b\sqrt{1-b^2},
		\]
		where
		\[
		A(a)=\frac{1-2ah}{h^2},
		\qquad
		B(a)=\frac{\sqrt{1-a^2}}{h}.
		\]
		For all $0<a,b\leq c$, we have $F(a,b)\leq m^2$;
		otherwise, slightly increasing $t$ would make both
		relative quotients exceed $m$. Thus equality is
		attained for some admissible pair.
		
		We claim that equality can be attained with $a=c$.
		Put $L=m^2-1>1$. If equality holds at $0<b<c$,
		then $L$ is the largest eigenvalue of
		\[
		\begin{pmatrix}
			A(a)&B(a)\\
			B(a)&0
		\end{pmatrix}.
		\]
		Consequently,
		\[
		0=h^2\bigl(L^2-LA(a)-B(a)^2\bigr)
		=[Lk-(L-1)a]^2-m^2.
		\]
		If $a<c$, increasing $a$ slightly makes the
		right-hand side negative, so the largest eigenvalue
		exceeds $L$, while its positive unit eigenvector
		remains admissible. This contradicts maximality.
		
		If instead $b=c$, then $t\leq1$ implies
		$a+c\geq k$, and hence
		\[
		\frac{a}{k-c}\geq\frac{c}{k-a}.
		\]
		Since $\norm{ru-v}_2^2$ is increasing in $r$
		whenever its value exceeds $1$, interchanging
		$a$ and $b$ cannot decrease $F(a,b)$.
		This proves the claim.
		
		Setting $a=c$, we obtain
		\begin{equation}\label{eq:bf-max}
			L=\max_{0\leq b\leq c}
			\{Ab^2+2Bb\sqrt{1-b^2}\},
		\end{equation}
		where
		\[
		A=\frac{1-2c^2(m-1)}{c^2(m-1)^2},
		\qquad B=\frac{d}{c(m-1)}.
		\]
		
		If the maximum occurs at an interior point,
		the eigenvalue equation $L^2-AL-B^2=0$ gives
		\[
		c[L(m-1)+1]=m,
		\]
		which is equivalent to
		\eqref{eq:banas-cubic}.
		The maximizing coordinate
		$b=L/\sqrt{L^2+B^2}$ satisfies $b\leq c$
		if and only if $L(m-1)\leq1$, or equivalently
		$m\leq\varphi$.
		
		If the maximum occurs at $b=c$,
		\eqref{eq:bf-max} reduces to
		\[
		m^2(m-1)^2=c^2(2-m)^2+d^2m^2,
		\]
		which is equivalent to
		\eqref{eq:banas-quartic}.
		The one-sided derivative condition at $b=c$ gives
		$m\geq4c^2(m-1)$.
		Combining this with \eqref{eq:banas-quartic}
		yields $m^2(2-m)\leq1$, and hence $m\geq\varphi$.
		
		Finally, the functions
		\[
		m\longmapsto m^2-m-1+\frac2m,
		\qquad
		m\longmapsto\frac{m^3(2-m)}{4(m-1)}
		\]
		are strictly increasing on $[\sqrt2,\varphi]$
		and strictly decreasing on $[\varphi,2]$,
		respectively. Their endpoint values are
		$1,\lambda_0$ and $\lambda_0^{-2},0$.
		This establishes the parameter ranges and
		uniqueness of the roots.
	\end{proof}
	
	Example~\ref{prop:banas-fraczek} exhibits a transition
	from an interior extremum to a boundary extremum at
	$\lambda=\sqrt5-1$, where
	\[
	\Jr(X_{\sqrt5-1})=\frac{1+\sqrt5}{2}.
	\]
	By self-duality and the reciprocal identity,
	\[
	\Jr(X_\lambda^*)=\Jr(X_\lambda),
	\qquad
	\Sr(X_\lambda^*)=\Sr(X_\lambda)
	=\frac{2}{\Jr(X_\lambda)}.
	\]

	\begin{example}\label{ex:saito-extreme}
		Consider the family of extreme absolute normalized
		norms studied by Saito, Sato and Tanaka
		\cite[Example~5.3]{saito2015}.
		For $1/2<\beta<1$, let
		$X_\beta=(\R^2,\norm{\cdot}_\beta)$, where
		\[
		\norm{(a,b)}_\beta
		=\max\left\{
		|a|+\frac{2\beta-1}{\beta}|b|,\ |b|
		\right\}.
		\]
		Put
		\[
		d_\beta=\min\left\{
		\frac{1-\beta}{\beta},
		\frac{2\beta-1}{\beta}
		\right\}.
		\]
		Then
		\begin{equation}\label{eq:saito-jr}
			\Jr(X_\beta)=\Jr(X_\beta^*)
			=1+\sqrt{1+d_\beta^2}-d_\beta,
		\end{equation}
		and
		\begin{equation}\label{eq:saito-sr}
			\Sr(X_\beta)=\Sr(X_\beta^*)
			=\frac{2}{1+\sqrt{1+d_\beta^2}-d_\beta}.
		\end{equation}
		Moreover,
		\[
		\Jr(X_\beta)>
		\max\{J(X_\beta),J(X_\beta^*)\}.
		\]
	\end{example}
	
	\begin{proof}
		Put
		\[
		c=\frac{1-\beta}{\beta}\in(0,1),
		\qquad d=\min\{c,1-c\}.
		\]
		Then
		\[
		\norm{(a,b)}_\beta
		=\max\{|a|+(1-c)|b|,\ |b|\},
		\]
		and the extreme points of $B_{X_\beta}$ are
		\[
		\pm p,\quad \pm q,\quad \pm w,
		\]
		where
		\[
		p=(1,0),\qquad q=(c,1),\qquad w=(-c,1).
		\]
		
		For $u,v\in S_{X_\beta}$, write
		\[
		M(u,v)=\max_{t>0}
		\min\{\norm{u+tv}_\beta,
		\norm{t^{-1}u-v}_\beta\}.
		\]
		We first observe that
		\begin{equation}\label{eq:saito-extreme-reduction}
			\Jr(X_\beta)
			=\max_{u,v\in\operatorname{ext}(B_{X_\beta})}
			M(u,v).
		\end{equation}
		Indeed, given nonzero $f,g\in X_\beta^*$,
		choose extreme points $u,v$ of $B_{X_\beta}$
		such that
		\[
		(f+g)(u)=\norm{f+g},\qquad
		(f-g)(v)=\norm{f-g}.
		\]
		By Lemma~\ref{lem:balance}, there exists $t>0$
		such that
		\[
		\norm{u+tv}_\beta=M(u,v),\qquad
		\norm{u-tv}_\beta=tM(u,v).
		\]
		Writing $k=Q_{X_\beta^*}(f,g)$, we obtain
		\[
		\begin{aligned}
			k(\norm{f}+t\norm{g})
			&\leq \norm{f+g}+t\norm{f-g}\\
			&=f(u+tv)+g(u-tv)\\
			&\leq M(u,v)(\norm{f}+t\norm{g}).
		\end{aligned}
		\]
		Thus $k\leq M(u,v)$, and
		\eqref{eq:saito-extreme-reduction} follows from
		Theorem~\ref{thm:dual}.
		
		By the coordinate symmetries and the identity
		$M(u,v)=M(v,-u)$, it suffices to consider
		collinear pairs and the three pairs
		\[
		(p,q),\qquad (p,-q),\qquad (q,w).
		\]
		For collinear pairs, the balanced value is $\sqrt2$.
		
		For the pair $(p,q)$ and $0<t\leq1$, we have
		\[
		\norm{p+tq}_\beta=1+t,\qquad
		\norm{t^{-1}p-q}_\beta=t^{-1}+1-2c.
		\]
		The balancing equation reduces to
		$t^2+2ct-1=0$, giving
		\[
		M(p,q)=1+\sqrt{1+c^2}-c.
		\]
		Similarly, for the pair $(q,w)$,
		\[
		\norm{q+tw}_\beta=1+t,\qquad
		\norm{t^{-1}q-w}_\beta=t^{-1}+2c-1
		\]
		whenever $0<t\leq1$. Hence
		\[
		M(q,w)=1+\sqrt{1+(1-c)^2}-(1-c).
		\]
		
		It remains to estimate $M(p,-q)$.
		Set
		\[
		r=\sqrt{1+d^2}-d,\qquad m=1+r.
		\]
		Since $0<d\leq1/2$, we have
		\[
		r\geq\frac{\sqrt5-1}{2},
		\qquad r^2=1-2dr.
		\]
		In particular, $r^{-1}\leq m$ and
		$r^2\geq1-2c$. Taking $t=r^{-1}$, we obtain
		\[
		\norm{t^{-1}p+q}_\beta=1+r=m
		\]
		and
		\[
		\begin{aligned}
			\norm{p-tq}_\beta
			&\leq\max\{1+(1-2c)t,t\}\\
			&\leq 1+r=m.
		\end{aligned}
		\]
		By the minimax identity in Lemma~\ref{lem:balance},
		it follows that $M(p,-q)\leq m$.
		
		Consequently, \eqref{eq:saito-extreme-reduction}
		yields
		\[
		\begin{aligned}
			\Jr(X_\beta)
			&=\max\{M(p,q),M(q,w)\}\\
			&=1+\sqrt{1+d^2}-d.
		\end{aligned}
		\]
		This proves \eqref{eq:saito-jr}, while
		\eqref{eq:saito-sr} follows from the
		reciprocal identity.
		
		Finally, the formulas established in
		\cite[Example~5.3]{saito2015} give
		\[
		\max\{J(X_\beta),J(X_\beta^*)\}
		=
		\begin{cases}
			\displaystyle\frac1\beta,
			&\frac12<\beta\leq\frac23,\\[6pt]
			\displaystyle\frac{3\beta-1}{\beta},
			&\frac23\leq\beta<1.
		\end{cases}
		\]
		Equivalently,
		\[
		\max\{J(X_\beta),J(X_\beta^*)\}=2-d.
		\]
		Therefore,
		\[
		\begin{aligned}
			\Jr(X_\beta)
			-\max\{J(X_\beta),J(X_\beta^*)\}
			&=\sqrt{1+d^2}-1\\
			&>0.
		\end{aligned}
		\]
		The proof is complete.
	\end{proof}
	
	It is particularly interesting that, at $\beta=2/3$,
	the classical James constants coincide:
	\[
	J(X_{2/3})=J(X_{2/3}^*)=\frac32,
	\]
	whereas
	\[
	\Jr(X_{2/3})=\Jr(X_{2/3}^*)
	=\frac{1+\sqrt5}{2}.
	\]
	Thus, even when the classical James constant is
	self-dual, the relative normalization may yield
	a strictly larger geometric invariant.
	More generally, this family shows that $\Jr(X)$
	need not coincide with the larger of $J(X)$
	and $J(X^*)$.

	\section*{Acknowledgements}
	
	Thanks to all the members of the Functional Analysis Research Team at the School of Mathematics and Statistics, Anqing Normal University, for their valuable discussions and corrections regarding the
	challenges and errors encountered in this article.

\end{document}